\documentclass[11pt,letterpaper]{amsart}
\usepackage[T1]{fontenc}
\usepackage[utf8]{inputenc}
\usepackage{amsmath,amssymb,amsfonts,amsthm,mathtools}
\usepackage[left=1in,right=1in,bottom=0.8in,top=0.8in]{geometry}
\usepackage{enumerate}
\usepackage{xcolor}
\usepackage{hyperref}

\newtheorem{theorem}{Theorem}[section]
\newtheorem{corollary}[theorem]{Corollary}
\newtheorem{proposition}[theorem]{Proposition}
\newtheorem{lemma}[theorem]{Lemma}
\theoremstyle{definition}
\newtheorem{notation}[theorem]{Notation}
\newtheorem{example}[theorem]{Example}
\theoremstyle{remark}
\newtheorem{remark}[theorem]{Remark}

\newcommand{\spec}{\operatorname{Spec}}

\newcommand{\Z}{\mathbb Z}
\newcommand{\Q}{\mathbb Q}
\newcommand{\F}{\mathbb F}
\newcommand{\A}{\mathbb A}
\newcommand{\cX}{\mathcal X}
\newcommand{\Sing}{\operatorname{Sing}}
\newcommand{\codim}{\operatorname{codim}}

\definecolor{refblue}{RGB}{30,90,180}
\definecolor{signal}{RGB}{203,23,206}
\hypersetup{
  colorlinks=true,linkcolor=refblue,citecolor=signal,urlcolor=signal,
  pdftitle={A partial result towards the Casas-Alvero Conjecture},
  pdfauthor={Soham Ghosh, Daniel Schaub, Mark Spivakovsky}}
\title{A partial result towards the Casas-Alvero Conjecture}
\author[Soham Ghosh]{Soham Ghosh}
\address{Department of Mathematics, University of Washington, Seattle, WA 98195-4350, USA}
\email{soham13@uw.edu}
\author[Daniel Schaub]{Daniel Schaub}
\address{Univ Angers, CNRS, LAREMA, SFR MATHSTIC, F-49000 Angers, France}
\email{daniel.schaub@univ-angers.fr}
\author[Mark Spivakovsky]{Mark Spivakovsky}
\address{CNRS, IMT UMR 5219, F-31062 Toulouse, France and CNRS, LaSol UMI 2001, UNAM, Mexico}
\email{mark.spivakovsky@math.univ-toulouse.fr}

\begin{document}
\renewcommand\thesubsection{\thesection.\Alph{subsection}}
\numberwithin{equation}{theorem}
\renewcommand\theequation{\thetheorem.\arabic{equation}}

\begin{abstract}
The Casas-Alvero conjecture predicts that every monic univariate polynomial of degree $n+1$ over a field of characteristic $0$ sharing a non-trivial common factor with each of its first $n$ Hasse--Schmidt derivatives is a power of a linear polynomial. Over an algebraically closed field, the conjecture in degree $n+1$ is equivalent to the variety of ordered tuples of roots of such polynomials being one-dimensional. In this paper, we show that for any algebraically closed field $K$ of arbitrary characteristic, the dimension of this variety is at most $\lfloor(n+1)/2\rfloor$ for all $n\geq3$. We prove this by showing that the equations corresponding to the last $\lceil(n+1)/2\rceil$ derivatives form a regular sequence for any choice of the common roots. More generally, we give two sufficient conditions for an arbitrary subsequence to be regular. We also study the sharpness of the dimension bounds in positive characteristic, describe the set of characteristics $p<n+1$ for which the conjecture fails and give sharp bounds on the number of distinct indices of the common roots which guarantee geometric reducedness and
normality of the corresponding partial intersections.
\end{abstract}

\maketitle

\section{Introduction and main results}\label{sec:intro}

Let $K$ be a field and $f(x)\in K[x]$ be a monic polynomial of degree $N>1$. We will denote the $i$-th Hasse--Schmidt derivative of $f(x)$ by $f^{(i)}(x)$, that is,
\[
 f(x+T)=\sum_{i=0}^N f^{(i)}(x)T^i.
\]
In characteristic $0$, the formal and Hasse--Schmidt derivatives are related via $d^if(x)/dx^i=i!f^{(i)}(x)$ (see \cite[\S1]{graf}). This paper is concerned with the following question posed by E.~Casas-Alvero in connection with his work \cite{C} on higher-order polar germs.

\smallskip
\noindent\textbf{Conjecture CA} (Casas-Alvero, 2001).
\emph{Let $f(x)$ be a monic univariate polynomial of degree $N$ over a field $K$ of characteristic $0$. Then $\gcd(f,f^{(i)})$ is non-trivial for each $i=1,\ldots,N-1$ if and only if $f(x)=(x-\alpha)^N$ for some $\alpha\in K$.}
\smallskip

Conjecture CA was originally posed using ordinary formal derivatives. Using Hasse--Schmidt derivatives, one can ask the same question over any field $K$ irrespective of the characteristic. We will call $f(x)$ a \emph{Casas-Alvero polynomial} (or a \emph{CA polynomial}) if $\gcd(f,f^{(i)})$ is non-trivial for each $1\leq i<N$, and denote by
$\mathrm{CA}_N(K)$ the assertion that every such polynomial is the $N$-th power of a linear polynomial over $K$. We use the same convention for $N=1$. In general, the conjecture is false in positive characteristic. For instance, $x^{p+1}-x^p$ is a counterexample in characteristic $p>0$ (see \cite[Proposition~3.1]{graf}).

In \cite[Proposition~2.1]{graf}, the authors related Conjecture CA over an algebraically closed field $K$ to the absence of $K$-rational points on a weighted projective $\Z$-scheme defined, after setting $f(0)=0$, by the vanishing of the resultants $R_i=\operatorname{Res}(f,f^{(i)})$, $1\leq i<N$. Using reduction modulo primes, they proved Conjecture CA over characteristic $0$ fields in degrees $p^k$ and $2p^k$ for any prime $p$ and $k\geq1$ (see \cite[\S2, Theorem]{graf}). We refer the reader to
\cite{DdJ,C-S,frutos,CLO,SS24a,SS24b} for further results in this direction.

More recently, the first author \cite{Go,Go1} reformulated Conjecture CA as a complete intersection problem in the space of roots of monic univariate polynomials. For any algebraically closed field $K$, we define the \emph{Casas-Alvero locus} in degree $N$ by
\[
X_N(K)=\left\{(\alpha_1,\ldots,\alpha_N)\in K^N\ \left|\ \prod_{\ell=1}^N(x-\alpha_\ell)\text{ is a CA polynomial}\right.\right\}.
\]
Then $\mathrm{CA}_N(K)$ holds if and only if $\dim X_N(K)=1$ (see \cite[Proposition~5.1]{Go}).

For $f(x)=\prod_{\ell=1}^N(x-\alpha_\ell)$, we have $R_i=\prod_{j=1}^N f^{(i)}(\alpha_j)$ (see \cite[p.~14, before (4.5)]{Go}). Thus, if $f(x)$ is a CA polynomial, for each $i$ we can choose $j_i$ such that $f^{(i)}(\alpha_{j_i})=0$. If $j_1=\cdots=j_{N-1}=j$, then $f(x)=(x-\alpha_j)^N$ by Taylor expansion at $\alpha_j$.

Write $N=n+1$. Translating the last root to the origin, we let $\underline x=(x_1,\ldots,x_n)$, $x_{n+1}=0$ and $R=K[\underline x]$. For $1\leq j\leq n$, consider the $K$-algebra automorphisms $\Phi_j$ of $R$ given by
\[
\Phi_j(x_\ell)=
\begin{cases}
x_\ell-x_j &\text{if }\ell\ne j,\\
-x_j &\text{if }\ell=j,
\end{cases}
\qquad\text{and let}\qquad \Phi_{n+1}=\operatorname{id}_R.
\]
Each $\Phi_j$ is an involution (see \cite[Proposition~4.11]{Go}). We will denote the elementary symmetric polynomial of degree $d$ by $\sigma_d$, with the convention that
$\sigma_0=1$ and $\sigma_d=0$ if $d$ exceeds the number of variables. For any choice of indices $1\leq j_1,\ldots,j_n\leq n+1$, let
\begingroup
\renewcommand\theequation{\thesection.\arabic{equation}}
\begin{equation}\label{Eq:Hdefinition}
 H_i=\Phi_{j_i}\bigl(\sigma_{n-i+1}(\underline x)\bigr),\qquad 1\leq i\leq n.
\end{equation}
Let $p_N\colon K^N\rightarrow K^n$ be the shift projection $p_N(\underline\alpha)=(\alpha_1-\alpha_N,\ldots,\alpha_n-\alpha_N)$. Thus, intersecting the loci in \cite[(4.7)]{Go} for $1\leq i\leq n$, we have
\begin{equation}\label{eq:translation}
\begin{aligned}
X_{n+1}(K)=p_N^{-1}\left(\bigcap_{i=1}^n\bigcup_{j=1}^N 
V\bigl(\Phi_j(\sigma_{N-i}(\underline x))\bigr)\right)\simeq \A^1_K\times
        \bigcup_{1\leq j_1,\ldots,j_n\leq N} V(H_1,\ldots,H_n).
 \end{aligned}
\end{equation}
\endgroup
The isomorphism is given by $\underline\alpha\mapsto(\alpha_N,p_N(\underline\alpha))$. As in \cite[\S4.3, (4.8)]{Go}, the restriction of Vieta's map
$\underline x\mapsto\bigl((-1)^d\sigma_d(\underline x)\bigr)_{d=1}^n$ to the union of the $V(H_1,\ldots,H_n)$'s over all choices of indices $1\leq j_1,\ldots,j_n\leq N$ is a finite surjection onto the coefficient cone $V(R_1,\ldots,R_n)$ for $f(0)=0$. The same resultants define the fiber over $K$ of the $N$-th arithmetic Casas-Alvero scheme in the weighted projective space $\mathbb P_K(1,\ldots,n)$. By \eqref{eq:translation}, $\mathrm{CA}_{n+1}(K)$ holds precisely when each member of this union consists of the origin. This gives the following reformulation.

\begin{proposition}[{\cite[Proposition~5.2]{Go}}]\label{reformulation}
Let $K$ be algebraically closed. Then $\mathrm{CA}_{n+1}(K)$ holds if and only if for all choices of indices $1\leq j_1,\ldots,j_n\leq n+1$, the homogeneous polynomials
$H_1,\ldots,H_n$ defined by \eqref{Eq:Hdefinition} form a regular sequence in $R$.
\end{proposition}

The main goal of this paper is to give sufficient conditions for a subsequence of $H_1,\ldots,H_n$ to be regular over an arbitrary field $K$. In characteristic $0$, it follows from
\cite[Theorem~5.21]{Go} that $H_i,\ldots,H_n$ form a regular sequence if at most $i+1$ distinct indices occur among $j_i,\ldots,j_n$. For any nonempty subset
$S\subseteq\{1,\ldots,n\}$, let $w_S=\#\{j_i\mid i\in S\}$. Our first main result is the following.

\begin{theorem}\label{main}
Let $K$ be any field and $\emptyset\ne S\subseteq\{1,\ldots,n\}$. Then the polynomials $H_i$, $i\in S$, form a regular sequence in $R$ in any order if at least one of the following holds.
\begin{enumerate}
 \item $w_S\leq\min S$.
 \item $n\geq3$ and $\#S\leq\min S+1$.
\end{enumerate}
\end{theorem}

In particular, for $n\geq3$, any two of the $H_i$ form a regular sequence. Note that the second assertion of Theorem~\ref{main} is independent of the choice of the indices $j_i$. Taking $S=\{\lceil n/2\rceil,\ldots,n\}$, we obtain the following dimension bound as an immediate corollary.

\begin{corollary}\label{weakdimensionbound}
Let $n\geq3$ and $K$ be algebraically closed. Then
\begin{equation}\label{eq:bound}
 \dim X_{n+1}(K)\leq n+1-\left\lceil\frac{n+1}{2}\right\rceil
                     =\left\lfloor\frac{n+1}{2}\right\rfloor.
\end{equation}
In fact, for any choice of $j_1,\ldots,j_n$, the sequence $H_{\lceil n/2\rceil},\ldots,H_n$ is regular. Furthermore, if $w=\#\{j_1,\ldots,j_n\}$, then
\[
 1+\dim R/(H_1,\ldots,H_n)\leq
 \min\left\{w,\left\lfloor\frac{n+1}{2}\right\rfloor\right\}.
\]
The bound by $w$ holds also for $n=1,2$.
\end{corollary}

For a fixed degree $m$, $\dim X_m(K)$ is independent of the choice of the algebraically closed field $K$ and depends only on its characteristic $p\geq0$, since the defining equations have integer coefficients (see \cite[Lemma~10.116.5]{Stacks}). Following \cite[Notation~5.3]{Go}, we will denote this dimension by $D_p(m)$. Using reduction modulo $p$ and Corollary~\ref{weakdimensionbound}, we obtain the following refinement.

\begin{corollary}\label{dimensionbound}
Let $p$ be a prime and write $N=n+1=p^\alpha u$, where $\alpha\geq0$ and $p\nmid u$. If $u\geq4$, then
\begin{equation}\label{eq:frob-bound}
 D_0(N)\leq D_p(N)=D_p(u)\leq u-\left\lceil\frac u2\right\rceil.
\end{equation}
\end{corollary}

In characteristic $0$, the first author proved that $D_0(N)\leq N^{21/40}$ for all sufficiently large $N$ (see \cite[Theorem~5.16]{Go}). Although the bound in \eqref{eq:bound} is asymptotically weaker, it has the advantage of a simpler proof, and holds in any characteristic.

\subsection{Sharpness of the bounds}\label{subsec:sharp}
We first consider the question of when equality holds in \eqref{eq:bound}. Let $K$ be algebraically closed of characteristic $2$ and consider
\[
 f(x)=(x-\alpha_1)(x-\alpha_2)^2(x-\alpha_3)^4.
\]
We claim that $f(x)$ is a CA polynomial for \emph{any} choice of $\alpha_1,\alpha_2,\alpha_3\in K$. Indeed, in the expansion of $f(x+T)$ the three factors contribute powers of $T$ of degrees $0$ or $1$, $0$ or $2$, and $0$ or $4$, respectively. By the uniqueness of the binary expansion of $i$, precisely one product contributes to the coefficient of $T^i$. For $1\leq i<7$, at least one of the three factors contributes its constant term. Thus $x-\alpha_j$ divides $f^{(i)}(x)$ for some $j$. Consequently, $X_7(K)$ contains the
three-dimensional linear subspace parametrized by $(\alpha_1,\alpha_2,\alpha_2,\alpha_3,\alpha_3,\alpha_3,\alpha_3)$. This, along with \eqref{eq:bound}, gives $D_2(7)=3$.

More generally, for a prime $p$, let $\omega_p(N)$ denote the number of nonzero digits in the base-$p$ expansion of $N$. In Proposition~\ref{prop:digitfamily} we determine when the polynomial $\prod_{j=1}^h(x-\alpha_j)^{m_j}$ is CA for any choice of the $\alpha_j$ and fixed multiplicities $m_1,\ldots,m_h$. As a consequence, we obtain the following.

\begin{corollary}[=Corollary~\ref{cor:attainment}]\label{intro:attainment}
Let $K$ be algebraically closed of characteristic $p>0$ and $N=n+1\geq2$. For each $1\leq w\leq\omega_p(N)$ there exist $j_1,\ldots,j_n$ such that
$\#\{j_1,\ldots,j_n\}=w$,
\[
 (H_1,\ldots,H_n)=(H_w,\ldots,H_n)
 \qquad\text{and}\qquad \dim R/(H_1,\ldots,H_n)=w-1.
\]
In particular, $D_p(N)\geq\omega_p(N)$.
\end{corollary}

Taking $N=p^h-1$, $h\geq2$, we see that $D_p(p^h-1)\geq h$ and that the bound by $w$ in Corollary~\ref{weakdimensionbound} is attained for arbitrarily large $w$, even for a fixed $p$. Furthermore, for all $\alpha\geq0$ we have
\[
 D_3(4\cdot3^\alpha)=D_2(5\cdot2^\alpha)=2,\qquad
 D_2(7\cdot2^\alpha)=3.
\]
Consequently, the upper bound in \eqref{eq:frob-bound} is attained in infinitely many degrees, with $u=4,5,7$, respectively. Already the equality $D_3(4)=2$ shows that $1/2$ is the smallest constant $c$ for which $D_p(N)\leq cN$ for all $N\geq4$ and in all characteristics.

On the other hand, for $q=p^e$, $e\geq1$, we show that over an algebraically closed field of characteristic $p$, the CA polynomials of degree $q+1$ are precisely the polynomials $(x-a)(x-c)^q$ (see Proposition~\ref{prop:pplusone}). In particular, $D_p(p^\alpha(q+1))=2$, whereas the upper bound in \eqref{eq:frob-bound} is
$\lfloor(q+1)/2\rfloor$ for $q\geq3$.

The following corollary gives a complete caracterization of the set of bad primes $p<N$.
\begin{corollary}[=Corollary \ref{badprimesdescripiton}] Consider a prime number $p<N$. Exactly one of the following conditions holds:
\begin{enumerate}
\item $p$ is a bad prime for $N$
\item there exist strictly positive integers $u$ and $e$, with $u<p$, such that $N=up^e$ and $p$ is a good prime for $u$.
\end{enumerate}
In particular, every prime $p<N$ that does not divide $N$ is a bad prime for $N$.
\end{corollary}
\begin{remark} The above corollary shows that  the von Bothmer--Labs--Schicho--de Woestijne reduction mod $p$ strategy from 2007 \cite{graf} is sufficient to distinguish between the good and the bad primes less than $N$.
\end{remark}

\subsection{Geometry of the partial intersections}\label{subsec:introgeometry}
Motivated by Theorem~\ref{main}, we consider the question of when the complete intersections defined by $H_i,\ldots,H_n$ are reduced, or even integral. For ease of notation, we will index these polynomials by their degrees. For $1\leq d\leq r\leq n$, let
\[
 G_d=H_{N-d},\quad I_r=(G_1,\ldots,G_r),\quad
 Y_r=\spec(R/I_r),\quad w_r=\#\{j_n,\ldots,j_{N-r}\},\quad b=N-w_r.
\]
Note that $r\leq b$ is precisely the hypothesis of Theorem~\ref{main} (1) for $S=\{N-r,\ldots,n\}$. For $r\leq b$ and a prime $p$, let $\eta_p(b,r)$ denote the number of integers in $\{r+1,\ldots,b\}$ prime to $p$ and let $\eta_0(b,r)=b-r$. Our next main result is the following.

\begin{theorem}[=Theorem~\ref{thm:geometry}]\label{intro:geometry}
Let $K$ be a field of characteristic $p\geq0$ and $1\leq r\leq b$. Then $Y_r$ is a complete intersection and the singular locus of $(Y_r)_{\overline K}$ has codimension at least
$\eta_p(b,r)$ in $(Y_r)_{\overline K}$. In particular, $Y_r$ is geometrically reduced if $\eta_p(b,r)\geq1$, and geometrically normal and geometrically integral if $\eta_p(b,r)\geq2$.
\end{theorem}

Concretely, taking $r=N-i$, we have $b-r=i-w_r$. Thus, over any field $K$, $H_i,\ldots,H_n$ define a geometrically reduced scheme if $i-w_r\geq2$, and a geometrically normal and geometrically integral scheme if $i-w_r\geq4$. Over fields of characteristic $0$ or $p>b$, the corresponding bounds are $1$ and $2$, respectively. We show that all four bounds are sharp even when $j_i=\cdots=j_n$ (see Proposition~\ref{prop:geomsharp}).

\subsection*{Acknowledgment}
SG was partially supported by a Simons Dissertation Fellowship SFI-MPS-SDF-00014771, NSF CAREER DMS-2044564 and NSF FRG DMS-2151718 grants.

\section{Preliminaries on the Casas-Alvero locus}\label{sec:prelim}

\subsection{Equations in the coefficients and in the roots}\label{subsec:coefficients}
Let $K$ be algebraically closed and $N=n+1\geq2$. Up to a translation, we may assume without loss of generality that $f(0)=0$. Let
\[
 f(x)=x^N+a_1x^{N-1}+\cdots+a_nx,\qquad A=K[a_1,\ldots,a_n].
\]
Note that for a CA polynomial in characteristic $0$, we can do this over $K$ even if $K$ is not algebraically closed (see \cite[\S2]{graf}). Clearly, $f(x)$ is CA if and only if
$(a_1,\ldots,a_n)\in V:=V(R_1,\ldots,R_n)\subseteq K^n$. Giving $a_j$ weight $j$, the resultant $R_i$ is homogeneous of degree $N(N-i)$ (see \cite[Definition~4.10]{Go}). Thus
$\mathrm{CA}_N(K)$ is equivalent to $V=\{0\}$, that is, $\dim V=0$.

We retain the notation of Section~\ref{sec:intro} for the equations in the roots. By the following lemma we may assume that any one prescribed $j_i$ equals $n+1$.

\begin{lemma}[{\cite[Lemmas~4.12 and 5.11]{Go}}]\label{composition}
For $1\leq k,\ell\leq n$, $k\ne\ell$, let $\tau_{k,\ell}$ be the transposition of $x_k$ and $x_\ell$. Then
\[
 \Phi_k\circ\Phi_\ell=\Phi_\ell\circ\tau_{k,\ell}.
\]
In particular, applying $\Phi_k$ to all the $H_i$ interchanges the
indices $k$ and $n+1$ among the $j_i$.
\end{lemma}

\subsection{Reduction modulo a prime}
Consider the resultants $R_i$ of Section~\ref{subsec:coefficients} over $\Z$ and put $B=\Z[a_1,\ldots,a_n]/(R_1,\ldots,R_n)$, with $\deg a_j=j$. As in \cite[\S4.3]{Go}, the $N$-th arithmetic Casas-Alvero scheme and its affine cone are, respectively,
\[
 \mathfrak X_N=\operatorname{Proj} B\subseteq\mathbb P_{\Z}(1,\ldots,n),
 \qquad \cX_N(\Z)=\spec B\subseteq\A^n_{\Z}.
\]
Thus in $\A^{n+1}_{\Z}$ the cone is defined by $a_{n+1}=0$ and $R_1=\cdots=R_n=0$, where $a_{n+1}$ is the constant term. We denote the base change of this cone to a field $K$ by $\cX_N(K)$. By monicity, the product formula for $R_i$ holds modulo $p$ even if the degree of $f^{(i)}$ drops (see \cite[p.~14, before (4.5)]{Go}). For $K$ algebraically closed, the $K$-points of $\cX_N(K)$ form the set $V$ of Section~\ref{subsec:coefficients}.

\begin{lemma}\label{lem:reduction}
For every prime $p$ we have
\begin{equation}\label{eq:fibers}
 \dim\cX_{n+1}(\overline\Q)\leq
 \dim\cX_{n+1}(\overline{\F}_p).
\end{equation}
In particular, $D_0(N)\leq D_p(N)$.
\end{lemma}

\begin{proof}
For any algebraically closed field $K$, by \eqref{eq:translation} and \cite[(4.8) and Lemma~5.4]{Go}, we have
\begin{equation}\label{eq:arithdim}
 \dim X_N(K)=1+\dim\cX_N(K)=2+\dim(\mathfrak X_N)_K,
\end{equation}
with the convention that $\dim\emptyset=-1$.

The structure morphism $\mathfrak X_N\rightarrow\spec\Z$ is projective, hence proper by \cite[Lemma~29.44.5]{Stacks}. By upper semicontinuity of fiber dimension
\cite[Lemma~37.30.5]{Stacks}, the dimension of the fiber over $(p)$ is at least that of the generic fiber. Since dimension is unchanged under extension of the ground field \cite[Lemma~10.116.5]{Stacks}, both assertions follow from \eqref{eq:arithdim} (cf.~\cite[(5.5)]{Go}).
\end{proof}

In particular, if $\mathrm{CA}_N(\overline\Q)$ holds, only finitely many primes $p$ can fail to satisfy $\mathrm{CA}_N(\overline{\F}_p)$ (see \cite[Remark~3.2]{graf}). These are the \emph{bad primes} for $N$.

\begin{proposition}[{cf.~\cite[proof of Proposition~2.6]{graf}, \cite[proof of Proposition~9]{DdJ}}]\label{pepowers}
Let $K$ be a perfect field of characteristic $p>0$ and let $N=p^\alpha u$, where $\alpha\geq0$ and $u\geq1$. A monic polynomial $f\in K[x]$ of degree $N$ is CA if and only if $f=f_0^{p^\alpha}$ for a monic CA polynomial $f_0$ of degree $u$.
\end{proposition}

\begin{proof}
Put $q=p^\alpha$. If $f$ is CA, then by \cite[Definition~5.5 and Lemma~5.6]{Go}, applied over $\overline K$, every exponent occurring in $f$ is divisible by $q$. Thus, by perfection, $f=f_0^q$ for some monic $f_0\in K[x]$. Comparing coefficients in $f_0(x+T)^q$, we see that $(f_0^q)^{(qj)}=(f_0^{(j)})^q$, all the other Hasse--Schmidt derivatives being zero. Hence $f_0^q$ is CA if and only if $f_0$ is CA.
\end{proof}

\section{Regular sequences and the dimension bound}\label{Proofs}

Throughout this section, unless otherwise mentioned, $K$ will be an arbitrary field. We will repeatedly use the fact that $m$ homogeneous polynomials of positive degrees form a regular sequence in a polynomial ring over $K$ if and only if the ideal they generate has height $m$ (see \cite[Lemmas~10.104.2 and 10.104.7]{Stacks}, applied at the
homogeneous maximal ideal). In particular, any subsequence of a homogeneous regular sequence is regular in any order.

\subsection{Specializing the prescribed roots}
Let $\underline y=(y_1,\ldots,y_a)$ and $\underline z=(z_1,\ldots,z_b)$ be two disjoint tuples of indeterminates over $K$.  In the proof of Theorem~\ref{main} (1) following Lemma~\ref{lem:basic}, after setting one of the $j_i=n+1$ for some $i\in S$, we let $\underline y$ consist of the distinct $x_{j_i}$ with $i\in S$ and $j_i\ne n+1$, and $\underline z$ of the remaining variables among $x_1,\ldots,x_n$. Thus $a=w_S-1$ and $b=n-a$. If $w_S=1$, $\underline y$ is empty.

\begin{lemma}\label{lem:basic}
Let $L_1,\ldots,L_m\in K[\underline y,\underline z]$ be homogeneous polynomials of positive degrees. If their images in $K[\underline z]$ modulo $(\underline y)$ form a regular sequence, then so do $L_1,\ldots,L_m$.
\end{lemma}

\begin{proof}
By hypothesis and \cite[Lemma~10.68.7]{Stacks}, the sequence $y_1,\ldots,y_a,L_1,\ldots,L_m$ is regular. The assertion follows by permuting this sequence.
\end{proof}

For a fixed $S$, let $c(j)=\#\{\ell\in S\mid j_\ell=j\}$, $C=\max_j c(j)$ and choose $j_{\max}$ such that $c(j_{\max})=C$. When $S=\{i,\ldots,n\}$ we denote by $\mathrm C_i$ the condition
\begin{equation}\label{eq:lessthani}
 \#\bigl(\{j_i,\ldots,j_n\}\setminus\{j_{\max}\}\bigr)<i,
 \quad\text{or equivalently}\quad \#\{j_i,\ldots,j_n\}\leq i.
\end{equation}
Here we count only distinct indices. Clearly $\mathrm C_i$ implies $\mathrm C_{i'}$ for $i'\geq i$ and holds whenever $i>n/2$.

\begin{proof}[Proof of Theorem~\ref{main} (1)]
Applying $\Phi_{j_{\max}}$ to the $H_i$, we may assume by Lemma~\ref{composition} that $j_{\max}=n+1$. Write $\underline x=(\underline y,\underline z)$ as above. Since
$a=w_S-1<\min S$, we have $b=n-a\geq n-i+1$ for each $i\in S$. Furthermore,
\begin{equation}\label{eq:specialization}
 H_i=\Phi_{j_i}(\sigma_{n-i+1}(\underline x))
     \equiv \sigma_{n-i+1}(\underline z)\pmod{(\underline y)}.
\end{equation}
By \cite[Example~10.136.8]{Stacks}, $K[\underline z]$ is free over the polynomial ring $K[\sigma_1(\underline z),\ldots,\sigma_b(\underline z)]$. Thus the right hand sides of \eqref{eq:specialization} form a regular sequence modulo $\left(\underline y\right)$. The assertion follows from Lemma~\ref{lem:basic}.
\end{proof}

\subsection{Eliminating the elementary symmetric functions}\label{sec:elimination}
By Theorem~\ref{main} (1), to prove part (2) of the theorem, it remains to consider $w_S=\#S=\min S+1$. In this case $b=n-\min S$ and the right hand side of \eqref{eq:specialization} vanishes for $i=\min S$. To see what equation we obtain in this case, we first consider all the degrees from $1$ through $N-\min S$.

\begin{notation}\label{not:elim}
Write $G_d=H_{N-d}$ and $I_r=(G_1,\ldots,G_r)$, $1\leq r\leq n$. By Lemma~\ref{composition} we may assume that $j_n=n+1$. Fix $r$ and write $\underline x=(\underline
y,\underline z)$ as in the proof of Theorem~\ref{main} (1), taking $S=\{N-r,\ldots,n\}$ and omitting the index $n+1$. Thus
\[
 w_r=\#\{j_n,\ldots,j_{N-r}\},\qquad a=w_r-1,\qquad b=N-w_r.
\]
For $1\leq d\leq r$ set $c_d=x_{j_{N-d}}$, so that $c_1=0$. Following \cite[(5.22)]{Go}, let $F_0=1$ and define $F_d,U_d\in K[\underline y]$ by
\begin{equation}\label{eq:rec}
 \begin{aligned}
 &F_d=-\sum_{h=0}^{d-1}\binom{N-h}{d-h}(-c_d)^{d-h}F_h,
                     \qquad 1\leq d\leq r,\\
 &\sum_{d=0}^r U_dt^d\equiv
 \frac{\sum_{d=0}^r F_dt^d}{\prod_{j=1}^a(1+y_jt)}
                   \pmod{t^{r+1}}.
 \end{aligned}
\end{equation}
In particular, $F_d$ and $U_d$ are homogeneous of degree $d$ whenever they are nonzero.
\end{notation}

The significance of the $U_d$ is that the equations $G_d=0$ successively give $\sigma_d(\underline z)=U_d$. In particular, for $d>b$ we obtain equations in $\underline y$ alone.

\begin{proposition}\label{prop:finitefree}
With notation as above, let $T_j=\sigma_j(\underline z)$ for $1\leq j\leq b$. Then
\[
 I_r=(\sigma_d(\underline z)-U_d\mid 1\leq d\leq r).
\]
Furthermore, $R/I_r$ is a free module of rank $b!$ over
\[
 \begin{cases}
 K[\underline y,T_{r+1},\ldots,T_b]&\text{if }r\leq b,\\
 K[\underline y]/(U_{b+1},\ldots,U_r)&\text{if }r>b.
 \end{cases}
\]
In the latter case $\operatorname{ht} I_r=b+\operatorname{ht}_{K[\underline y]}(U_{b+1},\ldots,U_r)$.
\end{proposition}

\begin{proof}
By \cite[Lemma~5.19 (i)]{Go}, we have $I_r=(\sigma_d(\underline x)-F_d\mid 1\leq d\leq r)$. On the other hand, by \eqref{eq:rec}, for $1\leq d\leq r$ we have
(cf.~\cite[p.~14, after (5.5)]{Go1})
\[
 \sigma_d(\underline x)-F_d
 =\sum_{h=1}^d\sigma_{d-h}(\underline y)
       \bigl(\sigma_h(\underline z)-U_h\bigr).
\]
Since $\sigma_0(\underline y)=1$, the equality $I_r=(\sigma_d(\underline z)-U_d\mid 1\leq d\leq r)$ follows by induction on $d$.

As in the proof of Theorem~\ref{main} (1), $R$ is free of rank $b!$ over $K[\underline y,T_1,\ldots,T_b]$. To obtain $R/I_r$ we set $T_d=U_d$ for $1\leq d\leq\min\{r,b\}$ and
$U_d=0$ for $b<d\leq r$. This proves the assertion on freeness by base change. The assertion on height follows by taking dimensions (see \cite[Lemmas~10.112.4 and
10.116.3]{Stacks}).
\end{proof}

\begin{remark}\label{rem:free}
Let $S$ be as in Theorem~\ref{main} (1) and take $j_{\max}=n+1$. Putting $b=N-w_S$, we see as above that $R/(H_i\mid i\in S)$ is free of rank $b!$ over
\[
 K[\underline y,T_k\mid 1\leq k\leq b,\ N-k\notin S].
\]
Indeed, each equation of degree $d$ eliminates $T_d$ in terms of $\underline y,T_1,\ldots,T_{d-1}$, whether or not all the lower degrees occur (see \cite[(5.9)]{Go}). Also, whenever $G_1,\ldots,G_r$ form a regular sequence, each successive quotient by $G_d$ contributes a factor $1-t^d$ to the Hilbert series (cf.~\cite[proof of
Proposition~10.58.7]{Stacks}). Thus
\[
 \operatorname{Hilb}_{R/I_r}(t)=\frac{\prod_{d=1}^r(1-t^d)}{(1-t)^n},\qquad e(R/I_r)=r!,
\]
where $e(R/I_r)$ denotes the multiplicity $\lim_{t\to1}(1-t)^{n-r}\operatorname{Hilb}_{R/I_r}(t)$.
\end{remark}

\subsection{Proof of Theorem~\ref{main} (2)}\label{subsec:second}
For $r=b+1$, by Proposition~\ref{prop:finitefree} it suffices to show that $U_r\ne0$. In characteristic $0$ this follows by computing the coefficients of pure powers in $U_r$ (see \cite[Theorem~5.20]{Go}). We will compute the coefficients of certain mixed monomials in $U_r$.

\begin{lemma}\label{lem:endpoint}
Let $\nu_j=\min\{d\mid c_d=y_j\}$, $1\leq j\leq a$. For any choice of integers $0\leq u_j<\nu_j$ with $d=u_1+\cdots+u_a\leq r$, the coefficient of $y_1^{u_1}\cdots y_a^{u_a}$ in $U_d$ is $(-1)^d$. In particular, $U_r\ne0$ if $r\leq\sum_{j=1}^a(\nu_j-1)$. For $r=b+1$, the polynomials $G_1,\ldots,G_r$ form a regular sequence if and only if $U_r\ne0$.
\end{lemma}

\begin{proof}
Put $J=(y_1^{\nu_1},\ldots,y_a^{\nu_a})$. Note that $c_d^d\in J$ for $1\leq d\leq r$. Indeed, if $c_d=y_j$, then $d\geq\nu_j$. It follows from the first equality in \eqref{eq:rec}, by induction on $d$, that $F_d\in J$ for $1\leq d\leq r$. Since $F_0=1$, expanding the right hand side of the second equality, we obtain
\[
 U_d\equiv(-1)^d
 \sum_{\substack{u_1+\cdots+u_a=d\\0\leq u_j<\nu_j}} y_1^{u_1}\cdots y_a^{u_a}\pmod J.
\]
This proves the first assertion since $J$ is a monomial ideal. If $r\leq\sum_j(\nu_j-1)$, we can choose the $u_j$ as above with $d=r$.

Finally, for $r=b+1$, Proposition~\ref{prop:finitefree} gives $\operatorname{ht} I_r=b+\operatorname{ht}_{K[\underline y]}(U_r)$. Since $U_r$ is homogeneous of positive degree if nonzero, we have $\operatorname{ht} I_r=r$ if and only if $U_r\ne0$ by Krull's principal ideal theorem \cite[Lemma~10.60.12]{Stacks}.
\end{proof}

\begin{proof}[Proof of Theorem~\ref{main} (2)]
In view of part (1), it remains to consider the case $w_S=\#S=\min S+1$. In particular, the $j_i$, $i\in S$, are pairwise distinct.

First assume that $\#S\geq3$. Put $r=N-\min S$ and $i_0=\max S$. By Lemma~\ref{composition} we may assume that $j_{i_0}=n+1$. For $i\in\{\min S,\ldots,n\}\setminus S$ take $j_i=n+1$. Thus $j_n=n+1$, $w_r=w_S$ and $b=N-w_S=r-1$.

Let $y_j=x_{j_{\min S}}$. Since $c_r=y_j$ and $c_d\ne y_j$ for $d<r$, we have $\nu_j=r$. As $a=\#S-1\geq2$, we can choose $k\ne j$. Then $\nu_k\geq2$ since $c_1=0$. By Lemma~\ref{lem:endpoint}, the coefficient of $y_ky_j^{r-1}$ in $U_r$ is $(-1)^r$. Thus $G_1,\ldots,G_r$ form a regular sequence and so do the $H_i$'s, for $i\in S$.

It remains to consider $S=\{1,i\}$, $i>1$. We may take $j_i=n+1$. Writing $d=N-i$, we have
\[
 H_i=\sigma_d(\underline x),\qquad
 H_1=\prod_{\substack{1\leq\ell\leq N\\\ell\ne j_1}}(x_\ell-x_{j_1}).
\]
We claim that none of the linear factors of $H_1$ divides $H_i$. Indeed, for $\ell=N$, setting $x_{j_1}=0$ gives the elementary symmetric function of degree $d\leq N-2$ in $N-2$ independent variables. Otherwise setting $x_{j_1}=x_\ell$ gives, after renaming the variables, $\sigma_d(u,u,z_1,\ldots,z_{N-3})$. For $d\leq N-3$, the coefficient of $z_1\cdots z_d$ is $1$. For $d=N-2$ the same holds for $u^2z_1\cdots z_{N-4}$, which is just $u^2$ when $N=4$. Here we used $n\geq3$. Thus $H_1$ and $H_i$ are relatively prime, and hence $\operatorname{ht}(H_1,H_i)=2$ (see \cite[Lemmas~10.60.12, 10.120.6 and 10.120.10]{Stacks}).
\end{proof}

\subsection{The dimension of the Casas-Alvero locus}

\begin{remark}\label{rem:nonmembership}
If $\mathrm C_i$ holds, or if $n\geq3$ and $i\geq\lceil n/2\rceil$, then $H_i,\ldots,H_n$ form a regular sequence by Theorem~\ref{main}. Indeed, for $S=\{i,\ldots,n\}$, condition $\mathrm C_i$ is precisely $w_S\leq\min S$, whereas in the second case $\#S=n+1-i\leq i+1$. In particular, $H_i$ is a nonzero divisor modulo $(H_{i+1},\ldots,H_n)$ and
\begin{equation}\label{eq:un}
 H_i\notin(H_1,\ldots,H_{i-1},H_{i+1},\ldots,H_n).
\end{equation}
For the latter assertion it suffices to take the homogeneous component of degree $N-i$, since $\deg H_j>N-i$ for $j<i$.
\end{remark}

\begin{proof}[Proof of Corollary~\ref{weakdimensionbound}]
Let $S_0=\{\lceil n/2\rceil,\ldots,n\}$. If $n=2m$, the only case for which $\mathrm C_m$ fails is when $j_m,\ldots,j_{2m}$ are pairwise distinct. Here we use Theorem~\ref{main}
(2). By the preceding remark, $\operatorname{ht}(H_1,\ldots,H_n)\geq\#S_0=\lceil(n+1)/2\rceil$. Consequently, for each choice of $j_1,\ldots,j_n$,
\begin{equation}\label{eq:boundonH}
 \dim V(H_1,\ldots,H_n)\leq n-\left\lceil\frac{n+1}2\right\rceil.
\end{equation}
This, along with \eqref{eq:translation}, gives \eqref{eq:bound}. Furthermore, $\mathrm C_w$ holds even for $n=1,2$. Applying Theorem~\ref{main} (1) to $H_w,\ldots,H_n$, we obtain $\dim R/(H_1,\ldots,H_n)\leq n-(n-w+1)=w-1$.
\end{proof}

\begin{proof}[Proof of Corollary~\ref{dimensionbound}]
By \cite[Lemma~5.6]{Go}, $D_p(N)=D_p(u)$. The result now follows from Lemma~\ref{lem:reduction} and Corollary~\ref{weakdimensionbound} for $u\ge4$.
\end{proof}

\begin{remark}\label{rem:smalldegrees}
For $u=1,2$ the locus $X_u(K)$ is the diagonal. For $u=3$ we have $D_p(3)=1$ for $p\ne2$, including $p=0$ (see \cite[Proposition~2.3 and Remark~3.2]{graf}), whereas $D_2(3)=2$ by Proposition~\ref{prop:pplusone} below.
\end{remark}

\section{Sharpness of the bounds}\label{sec:sharp}

Throughout this section, $K$ will denote an algebraically closed field of characteristic $p>0$.

\subsection{Prescribing the multiplicities of the roots}
Recall the example of a CA polynomial of degree $7$ in Section~\ref{subsec:sharp}. Note that no two of the multiplicities $1,2,4$ have a nonzero digit in the same position in their binary expansions. The following proposition generalizes this example to any positive characteristic and provides a converse as well.

\begin{proposition}\label{prop:digitfamily}
Let $m_1,\ldots,m_h$ be positive integers with $\sum_jm_j=N$. Then
\[
 f(x)=\prod_{j=1}^h(x-\alpha_j)^{m_j}
\]
is a CA polynomial for every $(\alpha_1,\ldots,\alpha_h)\in K^h$ if and only if, in each position of the base-$p$ expansions of the $m_j$, at most one of the $m_j$ has a nonzero digit.
\end{proposition}

\begin{proof}
Let $m_j=\sum_e m_{je}p^e$, $0\leq m_{je}<p$, be the base-$p$ expansion of $m_j$. For $1\leq d<N$, note that $(-1)^df^{(N-d)}(v)$ is the coefficient of $t^d$ in
\begin{equation}\label{eq:digitproduct}
 \prod_{j=1}^h(1+(\alpha_j-v)t)^{m_j}
    =\prod_{j,e}\bigl(1+(\alpha_j-v)^{p^e}t^{p^e}\bigr)^{m_{je}}.
\end{equation}
First assume that for each $e$, at most one of the $m_{je}$ is nonzero. Then $N_e:=\sum_j m_{je}<p$ is the $e$-th digit of $N$. Write $d=\sum_e d_ep^e$ in base $p$. Since the factors corresponding to $e$ in \eqref{eq:digitproduct} only contribute powers $t^{kp^e}$ with $0\leq k\leq N_e$, there are no carries. In particular, if $d_e>N_e$ for some $e$, then $f^{(N-d)}(v)$ is identically zero. Otherwise, fix any $e$ for which $d_e\ne0$ and let $j$ be the unique index such that $m_{je}\ne0$. Setting $v=\alpha_j$ makes the only factor contributing to this digit equal to $1$, whence $f^{(N-d)}(\alpha_j)=0$.

Conversely, suppose that for some $e$, $m_{je}\ne0$ for at least two distinct values of $j$. Clearly $p^e<N$. We claim that for each $1\leq k\leq h$, $f^{(N-p^e)}(\alpha_k)$ is a nonzero polynomial in the $\alpha_i$. Indeed, choose $j\ne k$ with $m_{je}\ne0$. Setting $v=\alpha_k$ in \eqref{eq:digitproduct} and treating $\alpha_i-\alpha_k$, $i\ne k$, as independent variables, the coefficient of $(\alpha_j-\alpha_k)^{p^e}t^{p^e}$ is $\binom{m_j}{p^e}=m_{je}\ne0$ in $K$ by Lucas's theorem. Thus $f^{(N-p^e)}(\alpha_k)=0$ defines a proper closed subset of $K^h$ for each $k$. By irreducibility of $K^h$, we can choose the $\alpha_i$ outside the union of these $h$ closed subsets. For this choice, $f$ and $f^{(N-p^e)}$ have no common root.
\end{proof}

Under the above condition on the digits, $h\leq\omega_p(N)$ and $N\geq1+p+\cdots+p^{h-1}\geq2^h-1$. Taking the $m_j$ to be the nonzero terms in the base-$p$ expansion of $N$ gives $h=\omega_p(N)$. Note that in the above proof we can choose a common root for each derivative independently of the values of the $\alpha_j$. This gives the following corollary.

\begin{corollary}\label{cor:attainment}
Let $N=n+1\geq2$. For every $1\leq w\leq\omega_p(N)$ there is a choice of $j_1,\ldots,j_n$ with $\#\{j_1,\ldots,j_n\}=w$ such that
\[
 I_n=I_{N-w}\qquad\text{and}\qquad \dim R/I_n=w-1.
\]
In particular, $D_p(N)\geq\omega_p(N)$.
\end{corollary}

\begin{proof}
Partition the nonzero terms $N_ep^e$ in the base-$p$ expansion of $N$ into $w$ nonempty sets and let $m_1,\ldots,m_w$ be their respective sums. For each $j$ fix one of the $m_j$ positions occupied by $\alpha_j$ in the ordered tuple of roots. If a digit of $d$ exceeds the corresponding digit of $N$, take $j_{N-d}$ to be the position fixed for
$\alpha_1$. Otherwise, write $d=p^ed'$ with $p\nmid d'$ and let $j$ be such that $N_ep^e$ is a summand of $m_j$. We take $j_{N-d}$ to be the position fixed for $\alpha_j$. In either case, by the proof of Proposition~\ref{prop:digitfamily}, the root so chosen is a common root of $f$ and $f^{(N-d)}$ for any choice of the $\alpha_j$. If $w>1$, we have $p^e<N$ whenever $N_e\ne0$. Taking $d=p^e$ for each such $e$, we see that all $w$ indices occur.

After renumbering the roots and the $\alpha_j$, we may assume that $j_n=N$ and that the last root is $\alpha_w$. Translating it to the origin, we obtain a point of $V(I_n)$ with
$\underline y=(\alpha_1-\alpha_w,\ldots,\alpha_{w-1}-\alpha_w)$, up to a permutation. Since the $\alpha_j$ are arbitrary and $K$ is infinite, $I_n\cap K[\underline y]=(0)$.

Put $b=N-w$. By Proposition~\ref{prop:finitefree}, $U_d$ belongs to this intersection for $b<d\leq n$, whence $U_d=0$. Keeping the same $\underline y$ and $\underline z$ and applying the proof of the proposition to the first $b$ equations, we obtain
\[
 I_n=(\sigma_1(\underline z)-U_1,\ldots,\sigma_b(\underline z)-U_b)
     =I_b=(H_w,\ldots,H_n).
\]
Since $R/I_n$ is free of rank $b!$ over $K[\underline y]$, we have $\dim R/I_n=w-1$. The last assertion follows from \eqref{eq:translation} by taking $w=\omega_p(N)$.
\end{proof}

\begin{example}\label{ex:equalities}
Fix a prime $p$. For any positive integer $h$ we have
\[
 D_p(p^h-1)\geq h,\qquad D_p(1+p+\cdots+p^{h-1})\geq h,\qquad D_p(p^h)=1.
\]
Indeed, the first two degrees have $h$ nonzero digits in base $p$, and $D_p(p^h)=D_p(1)=1$ by Proposition~\ref{pepowers}. Thus $D_p(N)$ is unbounded for each fixed $p>0$. For $(p,N)=(3,4),(2,5),(2,7)$, we have $\omega_p(N)=\lfloor N/2\rfloor$. Hence Corollaries~\ref{weakdimensionbound} and \ref{cor:attainment} give $D_3(4)=D_2(5)=2$ and $D_2(7)=3$. Applying \cite[Lemma~5.6]{Go} gives the equalities of Section~\ref{subsec:sharp}.
\end{example}

The following corollary gives a complete caracterization of the set of bad primes $p<N$.
\begin{corollary}\label{badprimesdescripiton} Consider a prime number $p<N$. Exactly one of the following conditions holds:
\begin{enumerate}
\item $p$ is a bad prime for $N$
\item there exist strictly positive integers $u$ and $e$, with $u<p$, such that $N=up^e$ and $p$ is a good prime for $u$.
\end{enumerate}
In particular, every prime $p<N$ that does not divide $N$ is a bad prime for $N$.
\end{corollary}

\subsection{CA polynomials of degree \texorpdfstring{$p^e+1$}{p\textasciicircum e+1}}
We will now show that for $N=p^e+1$, Proposition~\ref{prop:digitfamily} accounts for all the CA polynomials of degree $N$.

\begin{proposition}\label{prop:pplusone}
Let $q=p^e$, $e\geq1$. A monic polynomial of degree $q+1$ is CA if and only if it is of the form $(x-a)(x-c)^q$ for some $a,c\in K$. In particular, $D_p(p^\alpha(q+1))=2$ for all $\alpha\geq0$.
\end{proposition}

\begin{proof}
Let $f(x)$ be a CA polynomial of degree $q+1$. Without loss of generality assume $f(0)=0$. As in the proof of \cite[Lemma~5.6]{Go}, suppose that the coefficient of $x^i$ in
$f(x)$ is nonzero for some $2\leq i\leq q-1$ and take $i$ maximal with this property. Then $f^{(i)}(x)$ is equal to this coefficient, contradicting $R_i=0$. Thus, including the case $q=2$, we have
\[
 f=x^{q+1}+Ax^q+Bx=(x+A)(x^q+B)-AB.
\]
Since $f^{(1)}=x^q+B$ and $f^{(q)}=x+A$, a common root of $f$ with either derivative gives $AB=0$. Taking $a=-A$ and $c^q=-B$, we obtain $f=(x-a)(x-c)^q$, a form preserved under translation. The converse follows from Proposition~\ref{prop:digitfamily}. Consequently, $X_{q+1}(K)$ is the union of the permutations of the plane parametrized by $(a,c,\ldots,c)$. This, along with Proposition~\ref{pepowers}, proves the last assertion.
\end{proof}

\section{Geometry of the partial intersections}\label{sec:geometry}

\subsection{The singular locus}
Let $K$ be a field of characteristic $p\geq0$. In this section we study the partial intersections $Y_r$ introduced in Section~\ref{subsec:introgeometry}.
We retain the notation of Section~\ref{sec:elimination}. In particular, $a=w_r-1$, $b=N-w_r$ and $Y_r=\spec(R/I_r)$.

\begin{theorem}\label{thm:geometry}
Assume $1\leq r\leq b$ and let
\[
 \eta_p(b,r)=
 \begin{cases}
 b-r&\text{if }p=0,\\[2pt]
 b-r-\lfloor b/p\rfloor+\lfloor r/p\rfloor&\text{if }p>0.
 \end{cases}
\]
Then $Y_r$ is a complete intersection and
\[
 \codim_{(Y_r)_{\overline K}}\Sing\bigl((Y_r)_{\overline K}\bigr)
 \geq \eta_p(b,r).
\]
In particular, $Y_r$ is geometrically reduced if $\eta_p(b,r)\geq1$, and geometrically normal and geometrically integral if $\eta_p(b,r)\geq2$.
\end{theorem}

\begin{proof}
Since $w_r\leq N-r$, applying Theorem~\ref{main} (1) to $S=\{N-r,\ldots,n\}$, we see that $Y_r$ is a complete intersection of pure dimension $a+b-r$ over $K$ and over
$\overline K$. Thus we may assume without loss of generality that $K$ is algebraically closed (see \cite[Lemmas~10.44.4, 10.49.3, 33.10.3 and 33.10.4]{Stacks}).

We first study the intersection of $\Sing(Y_r)$ with the linear subspace $\underline y=0$. By Proposition~\ref{prop:finitefree}, the closed subscheme of $Y_r$ cut out by
$\underline y=0$ is
\[
 Z_{b,r}=\spec\bigl(K[\underline z]/
    (\sigma_1(\underline z),\ldots,\sigma_r(\underline z))\bigr)
 \subseteq\A^b_K.
\]
At a point of $Z_{b,r}$ the entries of the Jacobian matrix of $\sigma_d(\underline z)-U_d$, $1\leq d\leq r$, in the columns corresponding to the $z_j$ are (see \cite[proof of Lemma~5.13, Step~2]{Go})
\[
 \frac{\partial\sigma_d}{\partial z_j}
 =\sum_{k=0}^{d-1}(-z_j)^k\sigma_{d-1-k}(\underline z)
 =(-z_j)^{d-1},\qquad 1\leq d\leq r.
\]
Hence if at least $r$ of the $z_j$ are distinct, a Vandermonde minor of order $r$ is nonzero and $Y_r$ is smooth at the point by the Jacobian criterion \cite[Lemma~10.137.15]{Stacks}.

Now let $\gamma_1,\ldots,\gamma_t$ be the distinct nonzero coordinates of a point in $\Sing(Y_r)\cap Z_{b,r}$ and $m_1,\ldots,m_t$ their respective multiplicities. Since $t<r$ and the first $r$ elementary symmetric polynomials vanish, the argument of \cite[proof of Lemma~5.13, Step~1]{Go}, using Newton's identities and the Vandermonde determinant, gives $m_j=0$ in $K$ for each $j$. In particular, if $p=0$ the only possible point is the origin.

Suppose now that $p>0$ and let $s=\lfloor b/p\rfloor$. Since each $m_j$ is divisible by $p$, take $m_j/p$ copies of each $\gamma_j$ and complete these to an $s$-tuple
$\underline\beta$ by adding zeros. Up to permutation, $\underline z$ consists of $p$ copies of $\underline\beta$ and $b-ps$ zeros. Equating the coefficients of $T^{kp}$ in
\[
 \prod_{j=1}^b(1+z_jT)=
 \left(\prod_{j=1}^s(1+\beta_jT)\right)^p,
\]
we obtain $0=\sigma_{kp}(\underline z)=\sigma_k(\underline\beta)^p$ for $1\leq k\leq\lfloor r/p\rfloor$. As in the proof of Theorem~\ref{main} (1), the first $\lfloor r/p\rfloor$ elementary symmetric polynomials in $\underline\beta$ form a regular sequence. Since there are only finitely many permutations of the $z_j$, we have
$\dim(\Sing(Y_r)\cap Z_{b,r})\leq s-\lfloor r/p\rfloor$.

Let $W$ be an irreducible component of $\Sing(Y_r)$. By homogeneity of the maximal minors of the Jacobian matrix, $W$ contains the origin (see
\cite[Lemma~10.57.8]{Stacks}). Thus $W\cap Z_{b,r}$ is nonempty and is defined on $W$ by $y_1=\cdots=y_a=0$. In both cases, Krull's height theorem
\cite[Lemma~10.60.12]{Stacks} and the above computation give
\[
 \dim W-a\leq\dim(W\cap Z_{b,r})\leq b-r-\eta_p(b,r).
\]
Since $\dim Y_r=a+b-r$, this proves the assertion on the codimension.

Being a complete intersection, $Y_r$ is Cohen--Macaulay \cite[Lemma~10.135.3]{Stacks}. Thus by Serre's criteria \cite[Lemmas~28.12.3--28.12.5]{Stacks}, $Y_r$ is reduced if
$\eta_p(b,r)\geq1$ and normal if $\eta_p(b,r)\geq2$. In the latter case $Y_r$ is integral by \cite[Lemma~28.7.6]{Stacks}, since every irreducible component of $Y_r$ contains the origin.
\end{proof}

\begin{corollary}\label{cor:geometry}
Let $w=\#\{j_i,\ldots,j_n\}\leq i$. The scheme defined by $H_i,\ldots,H_n$ is geometrically reduced if $i-w\geq2$, and geometrically normal and geometrically integral if 
$i-w\geq4$. If $p=0$ or $p>b=n+1-w$, the bounds are $1$ and $2$, respectively.
\end{corollary}

\begin{proof}
Taking $r=n+1-i$, we have $b-r=i-w$. For $p>0$, at least one of any two consecutive integers is prime to $p$, whence $\eta_p(b,r)\geq\lfloor(i-w)/2\rfloor$. If $p=0$ or $p>b$, we have $\eta_p(b,r)=i-w$. The assertion follows from Theorem~\ref{thm:geometry}.
\end{proof}

\subsection{Sharpness of the bounds in Corollary~\ref{cor:geometry}}

\begin{proposition}\label{prop:geomsharp}
All four bounds in Corollary~\ref{cor:geometry} are sharp, even for $w=1$. In each case there are examples in infinitely many degrees.
\end{proposition}

\begin{proof}
Let $K$ be algebraically closed and take $j_1=\cdots=j_n=n+1$. Thus $w=1$, $b=n$, $Y_r=Z_{b,r}$ and $i-w=b-r$.

First assume that $p=0$ or $p>b$. For $r=b$ the only common zero of $\sigma_1(\underline z),\ldots,\sigma_b(\underline z)$ is the origin. By Proposition~\ref{prop:finitefree}, $Z_{b,b}$ has length $b!$, hence is nonreduced for $b\geq2$.

For $r=b-1$, we have $\prod_{j=1}^b(T-z_j)=T^b+C$ for some $C\in K$. Let $\zeta_1,\ldots,\zeta_b$ be the $b$ distinct $b$-th roots of unity. Then $Z_{b,b-1}(K)$ is the union of the permutations of the line parametrized by $(t\zeta_1,\ldots,t\zeta_b)$. Each line admits a unique such parametrization with first coordinate $t$. Thus we obtain $(b-1)!$ distinct lines through the origin. Hence for $b\geq3$, $Z_{b,b-1}$ is neither integral nor normal.

Now let $p=2$ and $b=2^h\geq4$. In this case $T^b+C$ is the $b$-th power of a linear polynomial. Thus the reduction of $Z_{b,b-1}$ is the diagonal. Since the diagonal has multiplicity $1$ and $Z_{b,b-1}$ has multiplicity $(b-1)!$ by Remark~\ref{rem:free}, $Z_{b,b-1}$ is nonreduced.

Finally, let $p=2$, $b=2^h\geq8$ and $r=b-3$. Since $\eta_2(b,r)=1$, $Z_{b,r}$ is reduced by Theorem~\ref{thm:geometry}. We claim that it is reducible. Indeed, its $K$-points correspond to the orderings of the roots of the polynomials $T^b+AT^2+BT+C$. Let $U$ be the open subset where the $z_j$ are pairwise distinct. It is nonempty, since $T^b+T$ has $b$ distinct roots.

Since $T^b+AT^2+BT$ is additive, $z_1+z_2+z_3$ is again a root, distinct on $U$ from $z_1,z_2,z_3$. Thus $U$ is the disjoint union of the closed subsets of $U$ defined by
\[
 z_1+z_2+z_3+z_j=0,\qquad 4\leq j\leq b.
\]
Permuting $z_4,\ldots,z_b$, we see that each of these subsets is nonempty. Hence $U$ is reducible and so is $Z_{b,r}$. Since all its irreducible components contain the origin, $Z_{b,r}$ is not normal.
\end{proof}

\section{Regular sequences of resultants}\label{sec:resultants}

We end by applying Theorem~\ref{main} to the resultants $R_i$ of $f=x^N+a_1x^{N-1}+\cdots+a_nx$ over an arbitrary field $K$. As in the proof of Proposition~\ref{prop:finitefree}, the graded $K$-algebra map
\[
 A\rightarrow R,\qquad a_d\mapsto(-1)^d\sigma_d(\underline x)
\]
makes $R$ a free $A$-module of rank $n!$. The product formula for $R_i$ and the expansion of $f(x_j+T)=T\prod_{\ell\ne j}(T+x_j-x_\ell)$ give
\[
 R_i\mapsto(-1)^{N(N-i)}\prod_{j=1}^N
                     \Phi_j\bigl(\sigma_{N-i}(\underline x)\bigr).
\]
Over $\overline K$, the inverse image of $V(R_i\mid i\in S)$ under Vieta's map is set-theoretically the union of the $V(H_i\mid i\in S)$ for all choices of indices $1\leq j_i\leq N$,
$i\in S$. Since Vieta's map is finite and surjective, \cite[Lemmas~10.112.4, 10.116.3 and 10.116.5]{Stacks} give
\[
 \operatorname{ht}_A(R_i\mid i\in S)
 =\min_{(j_i)_{i\in S}}\operatorname{ht}_R(H_i\mid i\in S).
\]
This, along with Theorem~\ref{main} (2), gives the following corollary.

\begin{corollary}\label{thm:resultants}
Let $n\geq3$ and $\emptyset\ne S\subseteq\{1,\ldots,n\}$. If $\#S\leq\min S+1$, the resultants $R_i$, $i\in S$, form a regular sequence in any order over any field. In particular this holds for every pair of resultants and for $S_0=\{\lceil n/2\rceil,\ldots,n\}$. Furthermore, for each $i\in S_0$ we have
\[
 R_i\notin(R_j\mid 1\leq j\leq n,\ j\ne i),\qquad
 R_i\notin\sqrt{(R_j\mid j\in S_0\setminus\{i\})}.
\]
\end{corollary}

\begin{proof}
By Theorem~\ref{main} (2) the above height is $\#S$, proving regularity by weighted homogeneity. Omitting $R_i$ from the sequence indexed by $S_0$ decreases the height by one, proving the assertion about the radical. Finally, $\operatorname{wt}(R_j)>N(N-i)$ for $j<i$. Thus, if $R_i$ belonged to the ideal of all the other resultants, taking the component of weight $N(N-i)$ would imply $R_i\in(R_{i+1},\ldots,R_n)$, a contradiction.
\end{proof}

In characteristic $0$, the second and third authors proved that none of the last three resultants belongs to the radical of the ideal generated by all the others (see \cite[Theorem~5]{SS}). Corollary~\ref{thm:resultants} gives nonmembership in the ideal itself for the last $\lceil N/2\rceil$ resultants over any field. Furthermore, for every $i\in S$, $R_i$ lies outside the radical of the ideal generated by the remaining resultants in $S$.

\begin{remark}\label{rem:resultants}
Note that the choice of the $\lceil N/2\rceil$ resultants in Corollary~\ref{thm:resultants} is important. For any fixed $p>0$ there are infinitely many degrees $N$ in which som
 $\lceil N/2\rceil$ resultants do not form a regular sequence in characteristic $p$. Indeed, let $q=p^e\geq3$, $N=2q-1$ and $f=x^qh$ with $h$ monic of degree $q-1$. Then $x^q$ divides $f^{(i)}$ for $1\leq i<q$, and $f^{(q)}=h$. Thus $R_1,\ldots,R_q$ vanish on a linear subspace of codimension $q-1$.

In characteristic $2$ this happens in every odd degree $N=2m+1\geq5$. Over $\overline K$, the polynomials involving only odd powers of $x$ are precisely those of the form $f=xg^2$ with $g$ monic of degree $m$. Since $f^{(1)}=g^2$ and $f^{(2j)}=x(g^{(j)})^2$, the $m+1$ resultants of orders $1,2,4,\ldots,2m$ vanish on this linear subspace of
codimension $m$.

Finally, let $N=q+1$, $q=p^e\geq2$. Over $\overline K$ the vanishing of $R_2,\ldots,R_{q-1}$ alone gives $f=x^{q+1}+Ax^q+Bx$ as in the proof of Proposition~\ref{prop:pplusone}. For $q=2$ this form is automatic. Now $R_1=0$ implies $AB=0$, whence $R_q=0$. By the Nullstellensatz and faithful flatness \cite[Theorem~10.34.1 and Lemma~10.82.15]{Stacks},
\[
 R_q\in\sqrt{(R_1,\ldots,R_{q-1})}.
\]
Thus the assertion of \cite[Theorem~5]{SS} concerning the last resultant in characteristic $0$ may fail in positive characteristic.
\end{remark}

\end{document}